\documentclass[11pt,letterpaper]{article}
\usepackage[letterpaper,margin=1.02in,top=1in,bottom=1.02in,headheight=14pt,headsep=17pt,footskip=30pt]{geometry}
\usepackage{amsmath,amssymb,amsthm,booktabs,enumitem,microtype}
\usepackage{fancyhdr,xcolor}
\usepackage{hyperref}
\definecolor{graphite}{HTML}{384754}
\definecolor{linkink}{HTML}{18465B}
\hypersetup{colorlinks=true,linkcolor=linkink,citecolor=linkink,urlcolor=linkink,
  pdftitle={Unimodality of Domination Polynomials of Trees with Small Domination Gaps},
  pdfauthor={Matthew Schaller},pdfsubject={Combinatorics, December 2026},
  pdfkeywords={domination polynomial, tree, upper domination number, unimodality}}
\newtheorem{theorem}{Theorem}[section]
\newtheorem{lemma}[theorem]{Lemma}
\newtheorem{proposition}[theorem]{Proposition}
\newtheorem{corollary}[theorem]{Corollary}
\theoremstyle{definition}

\theoremstyle{remark}

\newcommand{\E}{\mathbb{E}}
\setlist{topsep=4pt,itemsep=3pt,parsep=0pt,leftmargin=1.65em}
\setlist[itemize,1]{label=$\bullet$}
\begin{document}
\thispagestyle{plain}
\begin{center}
{\LARGE\bfseries Unimodality of Domination Polynomials of Trees\\[3pt]
with Small Domination Gaps\par}
\vspace{12pt}
{\large Matthew Schaller\par}
\vspace{5pt}
{\small\color{graphite} December 21, 2026\par}
\end{center}
\begin{abstract}
Let $g=\Gamma(T)-\gamma(T)$ be the difference between the largest and smallest sizes of minimal dominating sets of a tree $T$ of order $n$. We prove that the domination polynomial of $T$ is unimodal for $g\le8$. Any counterexample must satisfy $n\le g^2-4$, or $n\le g^2-6$ when $3\nmid g$. The order bounds follow by counting deletions from dominating sets and using a forest of critical pairs. For gaps five through eight, we exclude all 822 remaining parameter triples by integer certificates. These combine counts of dominating sets at adjacent sizes with restrictions from unmatched leaves and disjoint closed neighbourhoods. A separate enumeration through order 28 shows that the smallest tree with a non-log-concave domination polynomial has order 27 and is unique up to isomorphism.
\end{abstract}

\section{Introduction}
All graphs are finite and simple. A set $S$ dominates $G$ if $N[v]\cap S\ne\varnothing$ for every vertex $v$, where $N[v]$ is its closed neighbourhood. A dominating set is minimal if no proper subset dominates. Let $\gamma$ and $\Gamma$ denote the minimum and maximum cardinalities of a minimal dominating set. We call $g=\Gamma-\gamma$ the \emph{domination gap}. Write $\mathcal D_i$ for the family of dominating $i$-sets and $d_i=|\mathcal D_i|$. The domination polynomial is
\[
                 D(G,z)=\sum_{i=\gamma}^n d_i z^i, \qquad n=|V(G)|.
\]
Its coefficients are positive throughout this range because supersets of dominating sets dominate. A sequence is unimodal if it is nondecreasing up to an index and nonincreasing thereafter. It is log-concave if $d_i^2\ge d_{i-1}d_{i+1}$ at each internal index. For positive sequences the latter condition implies the former, by comparing successive ratios.

Alikhani and Peng~\cite{AP} conjectured unimodality for all graphs. Recent reports~\cite{EP,Hex} give counterexamples among bipartite graphs. For trees, Beaton and Schoonhoven~\cite[Corollary~17]{BS} proved it for $g\le2$. An unrefereed report~\cite{Hex} describes a proof for all sufficiently large trees. Our results do not rely on that report. The question for trees of arbitrary order and gap remains open to our knowledge.

\begin{theorem}\label{thm:main}
Let $T$ be a tree of order $n$ and gap $g$.
\begin{enumerate}[label=\textup{(\roman*)}]
\item If $D(T,z)$ is not unimodal, then $n\le g^2-4$, with $n\le g^2-6$ whenever $3\nmid g$.
\item If $g\le8$, then $D(T,z)$ is unimodal.
\end{enumerate}
\end{theorem}
\begin{theorem}[Computer-assisted]\label{thm:finite}
All trees of order at most 28 have unimodal domination polynomials. All trees of order at most 26 have log-concave domination polynomials. Exactly one unlabelled tree of order 27 and three of order 28 fail log-concavity.
\end{theorem}
Sections~2--5 prove part (i) by hand and settle $g\le4$. Section~7 completes part (ii) by exact arithmetic. Neither part uses the enumeration in Section~6, which proves Theorem~\ref{thm:finite}. Section~8 states exactly which parts have been formalised in Lean.

\section{Critical vertices and critical pairs}\label{sec:crit}
In earlier joint work on well-totally dominated trees, begun at the 2020 Clemson REU, a domination selector assigns an open-neighbourhood witness to each member of a minimal total dominating set~\cite[Definition~2.8 and Corollary~2.9]{WTD}. Here the closed neighbourhood allows a vertex to witness its own necessity.

For a dominating set $S$ let $X(S)$ count its \emph{critical} vertices, those whose deletion destroys domination. The other members of $S$ are \emph{removable}. Define $F_S$ on the removable vertices, joining $w$ and $z$ when $S\setminus\{w,z\}$ fails to dominate. Call its edges \emph{critical pairs} and put $P(S)=|E(F_S)|$. For each removable $w$ we have
\begin{equation}\label{eq:deg}
 X(S-w)=X(S)+\deg_{F_S}(w).
\end{equation}
Indeed, existing critical vertices remain critical and exactly the neighbours of $w$ in $F_S$ become critical. Throughout, $S-w$ and $S+w$ denote deletion and insertion of one vertex.

\begin{lemma}\label{lem:forest}
Let $S$ dominate a tree and set $j=|S|$ and $X=X(S)$. Then $F_S$ is a forest, $X\ge 2\gamma-j$, and $F_S$ has a matching of size at least $3\gamma-j-2X$.
\end{lemma}
\begin{proof}
Each edge $wz$ has a witness $x$ with $N[x]\cap S=\{w,z\}$. If $w,z$ are adjacent in the tree use that edge, and otherwise use the path $w,x,z$. The internal vertices of the latter paths lie outside $S$ and are distinct for different pairs. Thus a subdivision of $F_S$ lies in a tree.

A tree contains $\gamma$ pairwise disjoint closed neighbourhoods~\cite{MM}. To see this, root the tree and repeatedly record a deepest undominated vertex, selecting its parent or the vertex itself if it is the root. The selection dominates every vertex at distance at most two from the record and of no greater depth. Subsequent records have no greater depth since the undominated set only shrinks. The records therefore have disjoint closed neighbourhoods. Every dominating set meets all of them, and the construction gives a dominating set with one selection per record.

At least $2\gamma-j$ neighbourhoods meet $S$ in a singleton, necessarily critical. Let $k$ be the number containing no critical member of $S$. Then $k\ge\gamma-X$. They contain at least two members of $S$ each and at most $j-X$ in total. At least $3k-(j-X)\ge3\gamma-j-2X$ contain exactly two. Each such pair is an edge of $F_S$ since deleting both leaves the centre undominated. These pairs are disjoint.
\end{proof}

The estimates $2\gamma-j\le X\le2\Gamma-j$ for trees appear in~\cite[Lemmas 5 and 15]{BS}. Beaton and Brown~\cite[proof of Theorem~5.1]{BB} give $X\le2(n-\nu)-j$ for matching number $\nu$. On bipartite graphs K\H{o}nig's theorem gives $n-\nu=\alpha\le\Gamma$, where $\alpha$ is the independence number. We give a direct proof that also controls how often $X$ can remain unchanged when a vertex is added.

\begin{lemma}\label{lem:ext}
Let $R$ dominate a bipartite graph without isolated vertices. Put $Z=X(R)$ and $e=2\Gamma-|R|-Z$. Then $e\ge0$, and at most $2e$ vertices $y\notin R$ satisfy $X(R+y)=Z$. Furthermore,
\begin{equation}\label{eq:ext}
                   \sum_{y\notin R}\big(Z-X(R+y)\big)\ge Z-e.
\end{equation}
\end{lemma}
\begin{proof}
A private witness of $x\in R$ is a vertex $w$ with $N[w]\cap R=\{x\}$. A member of $R$ is critical exactly when it has a private witness. A witness inside $R$ must be $x$ itself. Following~\cite[Section~3]{BB}, split the critical vertices into $C_{\rm ext}$ with an outside witness and $C_{\rm int}$ with none. Each vertex of $C_{\rm int}$ is isolated in $G[R]$. Write $U=N(C_{\rm int})$ for the union of their open neighbourhoods. Choose one outside witness for each member of $C_{\rm ext}$. These witnesses are distinct and disjoint from $U$.

The larger colour class of $G-N[C_{\rm int}]$, together with $C_{\rm int}$, gives an independent set of size at least $(n+|C_{\rm int}|-|U|)/2$. It extends to a maximal independent set, which is a minimal dominating set. Thus $2\Gamma\ge n+|C_{\rm int}|-|U|$.

The number of outside vertices left after taking $U$ and the chosen witnesses is therefore
\[
                 0\le n-|R|-|U|-|C_{\rm ext}|\le e.
\]
Adding a vertex in $U$ makes some member of $C_{\rm int}$ removable. Adding a chosen witness makes its corresponding critical vertex removable if that is its only outside witness, since the added vertex also dominates the critical vertex itself. Any extra outside witness belongs to the leftover set and cannot be shared. Thus at most $e$ chosen witnesses and at most $e$ leftover vertices can preserve $Z$. No extension creates a new critical vertex. At most $e$ critical vertices have more than one outside witness. Every other critical vertex becomes removable in at least one extension, since each member of $C_{\rm int}$ has a neighbour. An extension may make several vertices removable. Counting all losses gives~\eqref{eq:ext}.
\end{proof}

The same independent set has size at least $(|R|+Z)/2$, since $n-|U|\ge |R|+|C_{\rm ext}|$. Taking $R$ to be a largest minimal dominating set gives $\alpha\ge\Gamma$. Conversely, a maximum independent set is a minimal dominating set. Thus $\alpha=\Gamma$ for these bipartite graphs.

Both bounds are sharp on paths. Partition $P_{6k}$ into consecutive triples and let $R$ consist of their middle vertices. All $2k$ members are critical. Each has both ends of its triple as private witnesses, and no vertex outside $R$ can dominate both ends. Thus all $4k$ extensions preserve $X(R)$. Here $\Gamma=3k$ by the alternating independent set and the Beaton--Brown bound applied to a largest minimal dominating set using a perfect matching. Hence $e=2k=Z$ and the total loss is zero.

\section{Counting across two consecutive sizes}\label{sec:two}
The singleton is immediate. Let $T$ be a tree on $n\ge2$ vertices and assume its coefficients are not unimodal. Choose a strict drop followed later by a strict rise. If the drop is $d_{k-1}>d_k$, choose the least $j>k$ with $d_{j-1}\le d_j$. This choice includes a possible plateau before the rise. Then $d_{j-2}>d_{j-1}>0$ and $j<n$ because $d_{n-1}=n>d_n=1$. Set
\[
             c=2j-n-1,\qquad t=n+1-j=j-c,\qquad r=c+j-2\gamma.
\]
Let $\mu_i$ be the average of $X$ over $\mathcal D_i$. Counting pairs of a dominating $i$-set and a removable member gives
$(i-\mu_i)d_i=(n-i+1)d_{i-1}$~\cite[Lemma~3]{BS}. Each dominating $(i-1)$-set has $n-i+1$ extensions. For $i=j-1,j$ this says
\[
   \mu_i-(2i-n-1)=(n-i+1)\frac{d_i-d_{i-1}}{d_i}.
\]
Hence $\mu_{j-1}<c-2$ and $\mu_j\ge c$. In particular $c\ge3$ and $t\ge2$. Lemma~\ref{lem:forest} gives $c-r+1\le\mu_{j-1}$, so $r\ge4$.

Choose $S$ uniformly from $\mathcal D_j$ and put $X=X(S)$, $P=P(S)$ and $Y=X-c$. Sum~\eqref{eq:deg} over the $j-X$ deletions from $S$ and then over all $S$. Each $R\in\mathcal D_{j-1}$ occurs once for each of its $t$ extensions, giving the exact identity
\begin{equation}\label{eq:exact}
 \sum_{S\in\mathcal D_j}\big[X(j-X)+2P\big]=t\sum_{R\in\mathcal D_{j-1}}X(R).
\end{equation}
Dividing by $d_j$ gives $\E[X(j-X)+2P]=\mu_{j-1}\E[j-X]$, where $\E[j-X]=td_{j-1}/d_j>0$. Subtracting $(c-2)\E[j-X]$ now yields
\begin{equation}\label{eq:neg}
              \E Y\ge0,\qquad \E[(Y+2)(t-Y)+2P]<0 .
\end{equation}

Put $b=2g-r$. Lemmas~\ref{lem:forest} and~\ref{lem:ext} give
\begin{equation}\label{eq:range}
  -r\le Y\le\min(t,b),\qquad 2P\ge 6\gamma-2j-4X=t-3r-4Y.
\end{equation}
In particular $b\ge1$, since $b\le0$ and $\E Y\ge0$ would force $Y=0$ everywhere, contradicting~\eqref{eq:neg}. Also $\gamma+\Gamma\le n$ since the complement of a minimal dominating set dominates in a graph without isolated vertices. A member without an outside neighbour could be deleted, since it has an inside neighbour and dominates no outside vertex. Now $t+r=2j-2\gamma$ and $3t=2n+2-2\gamma-r$, whence
\begin{equation}\label{eq:range2}
 4\le r<2g,\qquad t\equiv r\pmod2,\qquad c\le t+r-g-1,\qquad n\le3t+r-g-2 .
\end{equation}

\section{A uniform restriction on a counterexample}\label{sec:uniform}
The next proposition gives the quadratic bound and leaves three pairs $(r,t)$ at gap six above order 28.
\begin{proposition}\label{prop:uniform}
With the notation of Section~\ref{sec:two}, if $g\ge4$ then
\begin{equation}\label{eq:strong}
                         3t< r(2g-r).
\end{equation}
\end{proposition}
\begin{proof}
Define
\[
 H=c+b=2\Gamma-j,\quad D=H-X=b-Y,\quad s=t-b,\quad M=j-X=s+D .
\]
Here $0\le D\le2g$ and $M$ is the number of vertices of $F_S$. Put
\[
 m=\frac{(r-3)(r+t)}r,\qquad h=b+3-\frac{3t}{r},\qquad
 B_D=(b+2-D)(s+D)-m(b-D).
\]
Since $m\ge0$, subtracting $mY$ in~\eqref{eq:neg} gives $\E[B_D+2P]<0$. Put
$A_D=t-3r-4Y=s+4D-6g$. Direct expansion gives
\begin{align}
 B_D+A_D&=(2g-D)(D-h),\label{eq:fact1}\\
 B_D+M&=(2g-D)(D+3-h).\label{eq:fact2}
\end{align}
If $h\le0$, then $B_D+2P\ge B_D+A_D=(2g-D)(D-h)\ge0$ everywhere, so $h>0$. The slope $m$ makes $B_D+A_D$ vanish at the endpoint $D=2g$.

Assume for a contradiction that $3t\ge rb$. Then $0<h\le3$, $s>0$ since $r\ge4$, and $t\ge3$ since $rb\ge2g-1\ge7$. We will bound the same sum from two sides. At a fixed $S$ the weights will sum to at most $B_D+2P$, while at a fixed $R$ their sum will be nonnegative. Assign a weight to each incidence $(S,R)$ with $S\in\mathcal D_j$, $R\in\mathcal D_{j-1}$ and $R=S-w$. Write $d=\deg_{F_S}(w)$, $Z=X(R)$ and $e=2\Gamma-|R|-Z$. By~\eqref{eq:deg},
\begin{equation}\label{eq:e}
                Z=H-D+d,\qquad e=H+1-Z=D+1-d.
\end{equation}
Use $(u)_+=\max(u,0)$ and put
\[
 Q_D=\begin{cases}
 D(2g-D)/(s+D)&0\le D\le3,\\
 (2g-4)/(s+4)&D=4,\\
 0&D\ge5,
 \end{cases}\qquad
 W(S,R)=\begin{cases}
 d-1+Q_D&D\le3,\\
 (d-1)_++Q_D&D\ge4.
 \end{cases}
\]
The two parts of the definition use respectively the vertex count and the matching in $F_S$.

\paragraph{Sum for a fixed $S$.}
For $D\le3$, the sum is $2P-M+D(2g-D)\le2P+B_D$ by~\eqref{eq:fact2}. For $D\ge4$, Lemma~\ref{lem:forest} supplies a matching of at least $A_D/2$ edges. Hence at least $A_D$ vertices have positive degree and
\[
 \sum_w(d_w-1)_+\le 2P-A_D,\qquad d_w=\deg_{F_S}(w).
\]
By~\eqref{eq:fact1}, $B_D+A_D\ge(2g-D)(D-3)\ge M Q_D$. Thus in either case
\begin{equation}\label{eq:Sside}
                       \sum_R W(S,R)\le B_D+2P.
\end{equation}

\paragraph{Sum for a fixed $R$.}
Since $d=Z-X$, zero degree means the critical count was unchanged by extension. Of the $t$ extensions at most $2e$ have $d=0$ by Lemma~\ref{lem:ext}. A negative term requires $d=0$ and $D\le3$, so by~\eqref{eq:e} it suffices to consider $1\le e\le4$. In these four cases a term with $d=0$ is $Q_{e-1}-1$. A term with $d=1$ is $Q_e$, and a term with $d\ge2$ is at least one.

For $e=1$ and $t\ge4$, we have $Q_1=(2g-1)/(s+1)\ge4/t$. The sum is at least $(t-2)4/t-2\ge0$. If $t=3$, then $s\le2$. Now $d=D$ and each positive degree contributes at least two. This follows from $Q_1\ge7/3$, $Q_2\ge3$ and $d-1\ge2$ for $d\ge3$. One such term suffices.

Suppose $2\le e\le4$. For $e=4$ and $g\in\{4,5\}$, we have
$3t<r(2g+3-r)\le(g+3/2)^2$ by $h>0$. Thus $s\le9$ for $g=4$ and $s\le13$ for $g=5$. In both cases $Q_3\ge1$, so no term is negative.

For the other cases ($e=2,3$ with $g\ge4$, or $e=4$ with $g\ge6$), the displayed formula for $Q_D$ gives
\[
             Q_{e-1}\ge\frac{3e-1}{s+e},\qquad Q_e\ge\frac{2e}{s+e}.
\]
If $Q_{e-1}\ge1$ we are done. Otherwise $s\ge2e$ by integrality. Using $t\ge s+1$, the positive-degree terms contribute at least
\[
 (t-2e)\min(1,Q_e)\ \ge\ (s+1-2e)\frac{2e}{s+e}
 =2e\left(1-\frac{3e-1}{s+e}\right)\ \ge\ 2e(1-Q_{e-1}).
\]
This offsets every negative term. Summing~\eqref{eq:Sside} over $S$ and regrouping by $R$ now gives $\sum_S (B_D+2P)\ge0$, contradicting the strict negative expectation.
\end{proof}

\begin{corollary}\label{cor:bound}
If $g\ge4$ and $D(T,z)$ is not unimodal, then $n\le g^2-4$, strengthened to $n\le g^2-6$ when $3\nmid g$.
\end{corollary}
\begin{proof}
By~\eqref{eq:range2}, $p=r(2g-r)-3t$ is even. By Proposition~\ref{prop:uniform}, $p\ge2$. Therefore
\[
 n\le3t+r-g-2=g^2-2-(r-g)(r-g-1)-p\le g^2-4.
\]
If $3\nmid g$, attaining $g^2-4$ on the right would require $p=2$ and $r=g$ or $g+1$. But then $r(2g-r)$ is $g^2$ or $g^2-1$, neither congruent to $2$ modulo three. Since the product of consecutive integers is even, the right side drops by at least two.
\end{proof}

\section{The small gaps}\label{sec:small}
\paragraph{Gaps at most three.}
The range $4\le r<2g$ already excludes $g\le2$. Subtract $((r-2)(t+r)/r)Y$ inside~\eqref{eq:neg}. The expression becomes
$(Y+r)(2t/r-Y)+2P$ and still has negative expectation. Since $Y\ge-r$ and $P\ge0$, we need $2t<rb$. For $g=3$, either $r=5$, which requires $2t<5$ with $t$ odd and $t\ge2$, or $r=4$, which forces $t=2$ and $c\le2$ by~\eqref{eq:range2}. Both are impossible.

\paragraph{Gap four.}
For $r=4,5,6,7$ the largest integer $t\equiv r\pmod2$ with $3t<r(8-r)$ is respectively $4,3,2,1$. Since $3\le c\le t+r-5$ and $t\ge2$, the only pairs $(r,t)$ are $(4,4),(5,3),(6,2)$, all with $c=3$. As $-3\le Y\le t$, a negative summand in~\eqref{eq:neg} requires $Y=-3$, hence $X=0$.

In this case every closed neighbourhood contains at least two members of $S$. Among the $t-1$ vertices outside $S$, let $q$ have at least three neighbours in $S$. At least $2(t-1)+q$ edges cross the cut, so the forest $T[S]$ has at most $j-t-q$ edges and at least $t+q$ components. Each component has at least two vertices. A leaf in the component and its neighbour give a critical pair. Each of the $t-1-q$ outside vertices with two neighbours in $S$ gives another pair. The endpoints of each such pair are nonadjacent since a tree has no triangle. Different outside vertices give distinct pairs since a tree has no four-cycle. Thus $P\ge2t-1$ and the summand is at least $-(t+3)+4t-2=3t-5>0$, a contradiction.

\paragraph{Gap five.}
Corollary~\ref{cor:bound} gives $n\le19$ for any counterexample. Section~\ref{sec:cert} covers these orders.

\subsection{A separate argument for gap six above order 28}
Assume $g=6$ and $n\ge29$. For $r=4,\ldots,11$ the largest integer $t\equiv r\pmod2$ with $3t<r(12-r)$ is respectively $10,11,10,11,10,7,6,3$. Since $3t+r-8\ge29$, only the three pairs $(r,t)$ in the following table remain. They represent two, four and two triples $(n,\gamma,j)$, respectively. Retain $b,s,H,D,M,m,B_D,A_D$ from Proposition~\ref{prop:uniform}. In these rows $b<t$, $0\le D\le12$, and $\E[B_D+2P]<0$ as before. Set $a=-B_0/s$ and take $\lambda$ as shown.
\begin{center}
\begin{tabular*}{.91\linewidth}{@{\extracolsep{\fill}}rrrrrrrrr@{}}
\toprule
$r$ & $t$ & $b$ & $s$ & $m$ & $a$ & $B_1$ & $B_{10}$ & $\lambda$\\
\midrule
5&11&7&4& $32/5$&$11/5$&$8/5$&$26/5$&$12/5$\\
7&11&5&6&$72/7$&$11/7$&$6/7$&$24/7$&2\\
8&10&4&6&$45/4$&$3/2$&$5/4$&$7/2$&2\\
\bottomrule
\end{tabular*}
\end{center}
Here $D=0$ requires special attention because $B_0<0$. We distribute this deficit over its $s$ deletions and compensate at the extensions with $D>0$. We again count incidences $(S,R)$, using~\eqref{eq:e} with new weights. For $Z=X(R)$ define
\begin{center}
\begin{tabular*}{.72\linewidth}{@{\extracolsep{\fill}}lccc@{}}
\toprule
$W(S,R)$ & $Z<H$ & $Z=H$ & $Z=H+1$\\
\midrule
$D=0$ & impossible & $-a$ & $1-a$\\
$D\ge1$ & $0$ & $1$ & $\lambda D$\\
\bottomrule
\end{tabular*}
\end{center}
\paragraph{Sum for a fixed $S$.}
We claim that $\sum_R W(S,R)\le B_D+2P$. For the forest $F_S$ on $M\ge2$ vertices,
\[
                 \sum_w (d_w-1)_+\le\min(P,M-2).
\]
Indeed, after ignoring isolates the sum is twice the number of edges minus the number of remaining vertices, and if $P>0$ at least $P+1$ vertices remain.

For $D=0$, we have $d\in\{0,1\}$ and $W=d-a$. The sum is $2P-as=2P+B_0$.

For $1\le D\le10$, only degrees $D$ and $D+1$ have nonzero weights, since $Z=H-D+d$. With $\lambda=2$ the weights are at most $d$ if $D=1$ and at most $2(d-1)_+$ if $D\ge2$. Thus their sum is at most $2P$. For $\lambda=12/5$ the extra weight at degree $D+1$ is $(2/5)D$, so the total extra is at most $(2/5)(M-2)$. In every row
\[
                   B_D\ge(\lambda-2)(s+D-2)\qquad(1\le D\le10).
\]
The table verifies both endpoints, and the difference is concave in $D$.

For $D=11,12$ the matching of Lemma~\ref{lem:forest} has size at least $A_D/2$, where $A_D=s+4D-36$. The neighbours of a vertex in a forest form an independent set. Every matching edge has an endpoint outside this neighbourhood, so $d\le M-A_D/2=s/2+18-D\le10$. All weights vanish. Also $B_D+2P\ge B_D+A_D=(12-D)(D-h)\ge0$ since $h=b+3-3t/r< b+3\le10$.

\paragraph{Sum for a fixed $R$.}
If $Z<H$ all weights vanish. If $Z=H$, at most two extensions have $D=0$ by Lemma~\ref{lem:ext} with $e=1$. The sum is at least $t-2-2a\ge0$.
If $Z=H+1$, then $e=0$ and $d=D+1$. By~\eqref{eq:ext},
\[
                \sum_{S\supset R,\ |S|=j}D\ge H+1-t=n+2-3t+b .
\]
The three lower bounds at $n=29$ are $5,3,5$, respectively. At least one extension therefore has $D>0$. The positive weights total at least $12,6,10$, whereas the negative weights have total magnitude at most $(t-1)(a-1)$, respectively $12,40/7,9/2$. This includes equality in the first row. Thus $\sum_S(B_D+2P)\ge\sum_{S,R} W(S,R)\ge0$, the required contradiction.

This proves the order bounds for every gap and establishes unimodality by hand for $g\le4$, for $g=5$ when $n\ge20$, and for $g=6$ when $n\ge29$. Section~\ref{sec:cert} proves the result for all orders at gaps five through eight. It does not need the three special rows above.

\section{Finite verification}\label{sec:comp}
\begin{proof}[Proof of Theorem~\ref{thm:finite}]
The singleton has polynomial $z$. For orders 2 through 28 we give the exhaustive procedure implemented in \texttt{all\_trees.cpp}. It tests unimodality on every tree without filtering by the gap.

\paragraph{Isomorphism classes.}
A centroid is a vertex whose deletion leaves no component larger than half the tree. If there is an oversized component, moving along its incident edge into it strictly decreases the size of the largest component. Thus a centroid exists. If all components there have size less than $n/2$, then every other vertex has a component larger than $n/2$ towards the centroid. Otherwise an edge separates equal halves. Its endpoints are the two centroids, by the same argument for every other vertex.

A rooted type is determined by the multiset of its rooted branches. Build all such types through order 14 in increasing order, starting from a singleton. For each $n$, use the following disjoint constructions.
\begin{enumerate}
\item For one centroid, take all multisets of rooted branches of sizes strictly below $n/2$ summing to $n-1$. Attach their roots to a new vertex.
\item For two centroids, join the roots of an unordered pair of rooted types of order $n/2$, allowing the two types to agree.
\end{enumerate}
Isomorphisms preserve the centroid or centroid edge. Thus these constructions give every unlabelled tree exactly once. The program iterates over nondecreasing partitions of branch sizes with weakly increasing type indices at each size. Different types retain separate indices even when their polynomial states agree.

\paragraph{Coefficients.}
Use three rooted states, in the spirit of the recurrences of~\cite{KPS}, as in the tree computation of~\cite[Section~4.1]{DHP}. They count subsets by size that dominate all vertices except possibly the root. Write $A,B,C$ according as the root is selected, omitted but dominated, or undominated. A singleton has states $(z,0,1)$. Joining two roots and retaining the first gives
\begin{equation}\label{eq:join}
   \big(A(A'+B'+C'),\quad B(A'+B')+CA',\quad CB'\big).
\end{equation}
An undominated second root needs a selected first root. An undominated first root gains domination exactly when the second is selected. The completed polynomial is $A+B$. In particular the final join uses $(A+B)(A'+B')+AC'+CA'$.

\paragraph{Tests.}
Find the first nonzero coefficient and check positivity through $d_n$. Record any strict decrease, and report failure of unimodality if a strict increase occurs later. Independently count every tree for which $d_i^2<d_{i-1}d_{i+1}$ at some internal index. Each coefficient and each partial convolution sum counts at most $2^{28}$ sets. The sum of a coefficient at any order is below $2^{60}$ since there are fewer than $2^{32}$ trees at that order. Signed 32-bit coefficients and signed 64-bit products in the tests therefore suffice. The order totals are checked against \href{https://oeis.org/A000055}{OEIS A000055}.

\begin{center}
\begin{tabular*}{.97\linewidth}{@{\extracolsep{\fill}}lrrrr@{}}
\toprule
Order & Trees & Gap six & Not log-concave & Not unimodal\\
\midrule
2--23 & 23,942,358 & 5,043,404 & 0 & 0\\
24 & 39,299,897 & 7,524,401 & 0 & 0\\
25 & 104,636,890 & 20,472,386 & 0 & 0\\
26 & 279,793,450 & 48,603,208 & 0 & 0\\
27 & 751,065,460 & 124,212,897 & 1 & 0\\
28 & 2,023,443,032 & 297,237,481 & 3 & 0\\
\midrule
Total & 3,222,181,087 & 503,093,777 & 4 & 0\\
\bottomrule
\end{tabular*}
\end{center}
For the gap column we use $\alpha=\Gamma$ as proved in Section~2. The program computes $\alpha$ by retaining maxima $u,w$ with and without the root. Starting at $(1,0)$, joining the roots gives $(u+w',w+\max(u',w'))$. The gap calculation is auxiliary. The table excludes the singleton, which the program includes in its grand total. The last two columns establish the theorem.
\end{proof}

\paragraph{Related computation.}
Levain Arena~\cite{LA} lists a completed project on a unimodality census through the same order. Its public listing gives no detailed counts. The procedures and results above are independent of that project.

\subsection{Checks on the computation}\label{sec:check}
A second program, \texttt{center.cpp}, enumerates by the midpoint of a longest path. If it is an edge midpoint, the two rooted sides have equal height. If it is a vertex, at least two of its tallest branches have equal height. Conversely these constructions give the indicated centres. This program groups branches with identical order, height, polynomial data and independence data. For a class with $w$ rooted types used $k$ times the multiplicity is $\binom{w+k-1}{k}$. It tracks the polynomial by the number of omitted vertices and keeps the multiplicities when testing the coefficients. The two implementations agree at every order on the counts in the table.

The two programs share the combinatorial interpretation of the rooted states. To check their totals, the supplement also derives the sum of all domination polynomials of each order from a formal power series over rooted multisets. This calculation uses no tree list. All 432 sums of coefficients for $2\le n\le28$ and $0\le i\le n$ agree. Agreement of sums alone would not verify the individual inequalities.
\paragraph{A level-sequence enumeration.}
The programs \texttt{t23.c} and \texttt{t28.c} use the Wright--Richmond--Odlyzko--McKay algorithm~\cite{WROM} in a C port of the NetworkX generator. They compute $\Gamma$ directly by tracking private witnesses. The archived totals agree with the table at each order. The four exceptional trees match the centre-based codes up to isomorphism and have the same coefficients. The summaries for orders 24--28 omit the slice identifiers, so they do not by themselves establish disjoint coverage. The proof of Theorem~\ref{thm:finite} uses the centroid enumeration alone.

\paragraph{Small trees and exceptional cases.}

For all 987 trees of orders 1 through 12, generation by leaf attachment gives the same polynomials by direct subsets, inclusion--exclusion and the rooted recurrence. It checks the critical-pair and extension counts by direct deletions and insertions. For the four exceptions to log-concavity, direct subset enumeration and inclusion--exclusion independently recover the coefficients. In each case the only failure occurs at index 10.

We also tested the two fixed-set estimates of Proposition~\ref{prop:uniform} directly for trees through order 15. Taking $g\ge4$, $4\le r<2g$, $s>0$, $t\ge3$ and $0<h\le3$ gives 5,431 pairs $(T,j)$ and 32,252,160 incidences. Dropping the test $r<2g$ gives 10,895 pairs and 44,102,912 incidences. Both tests pass. The proof in Section~4 uses $b\ge1$ from~\eqref{eq:range2}.
\section{An integer proof for gaps five through eight}\label{sec:cert}
\begin{proposition}[Computer-assisted]\label{prop:eight}
Every tree with $5\le g\le8$ has a unimodal domination polynomial.
\end{proposition}

We count sets in a hypothetical counterexample. We first derive constraints that hold for any such tree. For each remaining parameter triple, the supplement gives an integer linear combination of the constraints that contradicts a strict drop. This argument uses no tree list.

\subsection{The parameters and the target}
Suppose a counterexample exists. Write $a=\gamma$ and $G=\Gamma=a+g$ in this section. If $a=1$, then $T$ is a star, $n=g+2$ and $D(T,z)=z(1+z)^{n-1}+z^{n-1}$. The extra coefficient raises $d_{n-1}$ to $n$, which is at most $\binom{n-1}{2}$ for $n\ge7$. Hence this case is unimodal. Otherwise choose $j$ as in Section~3. Use $c=2j-n-1$, $t=n+1-j$, $r=c+j-2a$. Corollary~\ref{cor:bound} gives the order bounds in the table below. For each $n$ retain exactly the pairs $(a,j)$ satisfying
\begin{equation}\label{eq:screen}
 2\le a,\quad 2a+g\le n\le2G,\quad a+2\le j<n,\quad
 c\ge3,\quad 4\le r<2g,\quad 3t<r(2g-r).
\end{equation}
These conditions follow from Section~3, Proposition~\ref{prop:uniform} and the fact that the larger colour class is independent. In particular the three special rows of Section~5.1 are not needed here.
\begin{center}
\begin{tabular*}{.9\linewidth}{@{\extracolsep{\fill}}rrrrr@{}}
\toprule
$g$ & Order bound & Triples with $n\le28$ & Triples with $n>28$ & Total\\
\midrule
5&19&22&0&22\\
6&32&99&8&107\\
7&43&142&84&226\\
8&58&182&285&467\\
\midrule
 & &445&377&822\\
\bottomrule
\end{tabular*}
\end{center}

For an integer depth $p\ge1$ restrict the sizes $i$ to $\ell\le i\le u$, with $\ell=\max(a,j-p)$ and $u=\min(n,j+p-1)$. Let $N_{i,x}$ count dominating $i$-sets $S$ with $X(S)=x$. Write $e_{i,x}=2G-i-x$. By Lemmas~\ref{lem:forest} and~\ref{lem:ext} we need only
\[
                \max(0,2a-i)\le x\le\min(i,2G-i).
\]
If $x=0$ then every closed neighbourhood meets $S$ at least twice. At least $2(n-i)$ edges cross the cut, so $T[S]$ has at least $n+1-i$ components, each of size at least two. Thus we omit $x=0$ when $i<2(n+1-i)$. Counting variables are nonnegative and out-of-range terms are zero.

The weak increase and the strictly negative target are
\begin{align}
   \sum_x N_{j,x}-\sum_x N_{j-1,x}&\ge0,\label{eq:rise}\\
   f:=\sum_x(x-c+2)N_{j-1,x}&=(t+1)(d_{j-1}-d_{j-2})<0.\label{eq:target}
\end{align}
The equality follows from the one-step deletion count in Section~3. We will certify $f\ge0$.

\subsection{Incidences between adjacent sizes}
For $\ell<i\le u$ let $I_{i,x,d}$ count pairs $(S,R)$ with $S$ counted by $N_{i,x}$, $R=S-v$ dominating and $\deg_{F_S}(v)=d$. Write
\[
             M=i-x,\qquad A=\max(0,3a-i-2x,2-x).
\]
Use $0\le d<M$ and retain only degrees for which $N_{i-1,x+d}$ is in range, by~\eqref{eq:deg}. Then
\begin{align}
 \sum_d I_{i,x,d}&=M N_{i,x},\label{eq:del}\\
 \sum_{d>0} I_{i,x,d}&\ge 2A N_{i,x},\label{eq:mat}\\
 \sum_d(d-1)_+ I_{i,x,d}&\le (M-2)_+N_{i,x}.\label{eq:for}
\end{align}
The first counts removable members. For the second, Lemma~\ref{lem:forest} gives the matching bound $3a-i-2x$. In addition, the two end edges of a longest path in a nonstar tree are disjoint leaf--support pairs. At least $2-x$ contain no critical vertex. Both endpoints of each such pair must be selected, since a single selected endpoint would be critical. Each gives a disjoint edge of $F_S$. Thus a matching of size at least $A$ exists. For the last inequality, a forest with $P>0$ edges has at least $P+1$ nonisolated vertices. Thus the excess over degree one sums to at most $P-1\le M-2$. The sum vanishes if $P=0$.

For $\ell\le i<u$ put $J_{i,x,d}=I_{i+1,x-d,d}$. Here $d$ is the loss of critical vertices when extending a set counted by $N_{i,x}$. Counting extensions and applying Lemma~\ref{lem:ext} gives
\begin{align}
 \sum_d J_{i,x,d}&=(n-i)N_{i,x},\label{eq:inc}\\
 J_{i,x,0}&\le 2e_{i,x}N_{i,x},\label{eq:none}\\
 \sum_d dJ_{i,x,d}&\ge (x-e_{i,x})N_{i,x}.\label{eq:loss}
\end{align}

\subsection{Unmatched leaves}
\begin{lemma}\label{lem:unmatched}
There is a maximum matching of $T$ whose unmatched vertices form a set $B$ of $L=2G-n$ leaves. For a dominating $i$-set $S$ let $k=|B\setminus S|$ and let $m(S)$ count the leaves in $B$ whose unique neighbour lies in $S$. Then
\[
                    k\le m(S)\le\min(L,e_{i,X(S)}).
\]
\end{lemma}
\begin{proof}
By Section~2 and K\H{o}nig's theorem $\nu=n-\alpha=n-G$. Among maximum matchings choose one covering as many nonleaves as possible. Suppose it misses a nonleaf $v$. Root at $v$. Follow an edge to a child, then the child's matching edge, and repeat downwards. Each odd-distance vertex reached must be matched, since otherwise the path augments the matching. Its mate is a child, since the incoming edge is unmatched. At even distance we can continue whenever there is a child. Finiteness therefore ends the path at a matched leaf. Switching its edges covers $v$ and uncovers only that leaf, a contradiction. Thus $n-2\nu=L$ leaves are unmatched.

Any omitted leaf forces its neighbour into $S$. For the upper bound, use $C_{\rm ext},C_{\rm int}$ from Lemma~\ref{lem:ext} with $R=S$. Send each external critical vertex to one outside witness, and each matched internal critical vertex to its mate. The images are outside $S$ and distinct. Indeed, the mates are adjacent to internal critical vertices, so none can be a private witness for an external critical vertex. The remaining critical vertices are unmatched internal ones. These are leaves in $B$ whose neighbours are absent. Hence $X(S)\le n-i+L-m(S)$.
\end{proof}

Fix this same $B$ for all sizes. Call a dominating set $C$ \emph{saturated} if $B\subseteq C$. Write $Y_{h,m,w}$ for the number of saturated $h$-sets with $m(C)=m$ and $X(C)=w$. Count each leaf separately even when leaves share a neighbour. Precisely $m$ leaves of $B$ in $C$ are removable, and any subset of these can be deleted simultaneously. The other $L-m$ leaves are critical. Retain the ranges
\begin{align*}
 \ell\le h\le\min(n,u+L),\qquad &\max(0,h-u)\le m\le\min(L,h-a),\\
 \max(L-m,2a-h)\le w &\le \min(h-m,2G-h-m).
\end{align*}
Indeed, deleting all $m$ removable leaves gives $h-m\ge a$. The bounds on $w$ follow from the leaf counts and Lemmas~\ref{lem:forest} and~\ref{lem:unmatched}. We include $h>u$ whenever a deletion can reach the chosen range of sizes.

Every dominating $i$-set $S$ has the unique completion $C=S\cup B$. Conversely an $h$-set counted by $Y_{h,m,w}$ gives $\binom{m}{k}$ such sets for $k=h-i$ with $0\le k\le m$. The value $m$ is unchanged since no two unmatched vertices are adjacent. Let $\operatorname{Crit}(S)$ be the set of critical members of $S$ and $v_y$ the neighbour of a leaf $y\in B$. Then
\[
   \operatorname{Crit}(S)=\operatorname{Crit}(C)\cup\{v_y:y\in B\setminus S\}.
\]
Indeed, only removable leaves were deleted, so each old critical member stays critical. Each omitted leaf is a private witness for its neighbour. Conversely, a new private witness must be a deleted leaf or its neighbour, since only these closed neighbourhoods lose members. In either case the neighbour remains selected, so it is the newly critical member. Distinct omitted leaves may have the same neighbour. Consequently
\[
             b_-:=\max(w,L-m+\mathbf 1_{k>0})\le X(S)\le w+k=:b_+ .
\]
For fixed $i$, let $\sum^{(i)}$ range over the retained $(h,m,w)$ with $0\le h-i\le m$, using $k=h-i$ in the summand. For $\max(0,2a-i)\le z<\min(i,2G-i)$ we have
\begin{align}
 \sum\nolimits^{(i)} \binom{m}{k}Y_{h,m,w}&=\sum_x N_{i,x},\label{eq:total}\\
 \sum\nolimits^{(i)} \mathbf 1_{b_+>z}\binom{m}{k}Y_{h,m,w}&\ge\sum_{x>z}N_{i,x},\label{eq:upper}\\
 \sum\nolimits^{(i)} \mathbf 1_{b_-\le z}\binom{m}{k}Y_{h,m,w}&\ge\sum_{x\le z}N_{i,x}.\label{eq:lower}
\end{align}
Equation~\eqref{eq:total} holds independently of $z$.

For a set $S$ missing $k$ leaves of $B$, replace a selected leaf of $B$ whose neighbour is absent by that neighbour. This preserves domination and increases the number missing by one. The removed leaf determines the inserted neighbour, so recording the leaf recovers $S$ from the image. There are $L-m$ choices before the exchange and at most $k+1$ preimages per image. Thus for $0\le k\le\min(n-i,L)$,
\begin{equation}\label{eq:swap}
  (k+1)\sum_{m,w}\binom{m}{k+1}Y_{i+k+1,m,w}
       \ge\sum_{m,w}(L-m)\binom{m}{k}Y_{i+k,m,w}.
\end{equation}
Here a binomial coefficient vanishes if its lower index exceeds its upper index.

Finally, for $\ell\le i<u$ we have
\begin{align}
 \sum_{m,w}(i+1-m-w)Y_{i+1,m,w}&=(n-i)\sum_{m,w}Y_{i,m,w},\label{eq:cnt}\\
 \sum_w(i+1-m-w)Y_{i+1,m,w}&\ge(n-i-L+m)\sum_wY_{i,m,w}
                   \quad(0\le m\le L).\label{eq:mono}
\end{align}
Every extension of a saturated set stays saturated. Conversely a saturated $(i+1)$-set has exactly $i+1-w-m$ removable members outside $B$. This gives~\eqref{eq:cnt}. At most $L-m$ distinct absent neighbours can increase $m$ upon insertion. Counting extensions that keep $m$ fixed and bounding their number by all reverse deletions at that $m$ gives~\eqref{eq:mono}.

\subsection{A packing inequality across three sizes}
The preceding estimates constrain the large values of $X$. We now control how many sets can have small $X$ at consecutive sizes. For a fixed integer $z$ put
\[
 \mathcal A_i=\{S\in\mathcal D_i:X(S)\le z\},\qquad
 A_i=|\mathcal A_i|,\qquad E_i=\sum_{x\le z}(i+x-2a)N_{i,x}.
\]
Adding a vertex cannot create a critical member, so every extension of a set in $\mathcal A_i$ belongs to $\mathcal A_{i+1}$.

\begin{lemma}\label{lem:packed}
Set $q=\max(0,n-3a+2)$. For $\ell\le i\le u-2$,
\begin{equation}\label{eq:flat}
 (n-2a)A_i+2q A_{i+1}\ \le\ E_i+3E_{i+1}+3E_{i+2}.
\end{equation}
\end{lemma}
\begin{proof}
Use $a$ disjoint closed neighbourhoods as in Lemma~\ref{lem:forest}. Call each a block and call a neighbour of a leaf a support. For every support $v$ choose a leaf $y$ adjacent to it. Some block contains $v$, since otherwise $\{y,v\}$ could be added, contradicting the domination number. Replace that block by $\{y,v\}$. No other block contains $y$, as any such block would contain $v$ too. The packing still has size $a$. Each new two-vertex block contains only one support, so the replacements can be made successively.

Let $s$ be the number of supports and $b$ the number of leaves. The nonleaves induce a tree with at least two vertices, so a support with $b_v$ leaf neighbours has degree at least $b_v+1$. The sum of $\deg(v)-2$ over nonleaves is $b-2$, of which the supports account for at least $b-s$. The centres of the remaining $a-s$ blocks are nonleaves other than supports. Their total degree excess over two is at most $s-2$. Hence the union of the blocks has size at most
\[
                  2s+3(a-s)+s-2=3a-2 .
\]
Write $U$ for the unused vertices. We have $|U|\ge q$.

For $S\in\mathcal A_i$ let $r_H=|S\cap H|$ in each block $H$. Each $r_H\ge1$ and every singleton intersection yields a distinct critical vertex. Therefore
\[
 i+X(S)-2a\ \ge\ |S\cap U|+\sum_H(r_H-2)_+ .
\]
We count the contributions on the right across three sizes.

Fix a block $H$ of size $b_H$. For every $S\in\mathcal A_i$ distribute $b_H-2$ units as follows. If $r_H\ge2$, assign $r_H-2$ units to $S$ and one to each extension by a missing vertex of $H$. A receiving set at size $i+1$ with $r'$ selected in $H$ can receive at most $r'$ units, and then $r'\ge3$, so $r'\le3(r'-2)$. If $r_H=1$ and $b_H\ge3$, distribute $b_H-2$ equally among the $\binom{b_H-1}{2}$ extensions by two missing vertices of $H$. Each share is $2/(b_H-1)\le1$. A receiving set at size $i+2$ has three selected in the block and at most three preimages. For $b_H=2$ there is nothing to assign.

For each $v\in U$ let $o_i(v)$ count the sets in $\mathcal A_i$ containing $v$. Inserting $v$ when absent proves $A_i\le o_i(v)+o_{i+1}(v)$. Adding twice this inequality at the next size gives
\[
 A_i+2A_{i+1}\le o_i(v)+3o_{i+1}(v)+2o_{i+2}(v).
\]
Sum over blocks and unused vertices. The coefficient of $A_i$ is $\sum_H(b_H-2)+|U|=n-2a$, and that of $A_{i+1}$ is $2|U|\ge2q$. The total assigned at each of the three sizes is bounded by the corresponding term on the right of~\eqref{eq:flat}.
\end{proof}

\subsection{Verification of the integer identities}
\begin{proof}[Completion of the proof of Proposition~\ref{prop:eight}]
Use~\eqref{eq:rise} and~\eqref{eq:del}--\eqref{eq:flat}, taking $\max(0,2a-i)\le z\le2G-i$ in~\eqref{eq:flat}. Write each inequality as a linear form $R_b\ge0$, and each equality as its left side minus its right side, $R_b=0$. Each variable $v$ is an entry of $N,I$ or $Y$.

For each triple the accompanying record gives $p$, a positive integer $K$ and integer multipliers $\lambda_b$. Check that $\lambda_b\ge0$ on inequality rows. For every variable compute the residual
\[
                   \rho_v=K[v]f-\sum_b\lambda_b[v]R_b,
\]
where $[v]$ denotes the coefficient of $v$. If every residual is nonnegative, then
\begin{equation}\label{eq:cert}
                     Kf=\sum_b\lambda_b R_b+\sum_v\rho_v v\ge0 ,
\end{equation}
contradicting~\eqref{eq:target}. Equality on the right suffices.

The table reports all records in \texttt{gap5.jsonl} through \texttt{gap8.jsonl}. The four middle columns give the number of certificates at each depth. The final column counts the variable coefficients checked in~\eqref{eq:cert}.
\begin{center}
\begin{tabular*}{.9\linewidth}{@{\extracolsep{\fill}}rrrrrrr@{}}
\toprule
$g$ & Triples & $p=1$ & $p=2$ & $p=3$ & $p=4$ & Coefficients\\
\midrule
5 &22&22&0&0&0&3,196\\
6 &107&102&5&0&0&24,222\\
7 &226&178&45&3&0&83,512\\
8 &467&285&157&21&4&271,875\\
\midrule
 &822&587&207&24&4&382,805\\
\bottomrule
\end{tabular*}
\end{center}

The program \texttt{check.py} lists the triples by~\eqref{eq:screen} and subtracts weighted rows from $Kf$. The second verifier, \texttt{alternate.py}, loops over $(r,t,c)$ from Section~3. It recovers $n=c+2t-1$, $a=c+(t-r)/2$ and $j=c+t$ and checks each variable separately. Both verify complete coverage and all required signs using integer arithmetic. The checks establish~\eqref{eq:cert} in every case, completing the proof.
\end{proof}

\paragraph{A sample coefficient.}
For $(g,n,a,j)=(5,9,2,7)$ the record has $p=1$ and $K=36$. Consider $I_{7,1,1}$. The deletion equality contributes $6$, the matching bound contributes $12$ and the extension equality for $(i,x)=(6,2)$ contributes $-18$. The sum is zero, as required for this coordinate. Other coordinates can have positive residuals. The multipliers were found by linear programming and rational reconstruction. Verification requires neither a solver nor a numerical tolerance.

\paragraph{Further arithmetic checks.} Two further programs check the supplied records. The verifier \texttt{mycheck8.py} generates the triples from~\eqref{eq:screen}, builds every row and computes the residuals in exact integer arithmetic. The C++ program \texttt{radix.cpp} enumerates the triples via $L=2G-n$, evaluates the residual expression at successive powers of a base exceeding twice a bound on the absolute residuals, and recovers the individual coefficients from signed digits. All four programs agree on the 822 certificates and 382{,}805 variable coefficients.

\paragraph{Checks against actual trees.}
For all 5,433 nonstar trees of orders 4 through 14, direct subset counts gave 11,577,667 dominating sets and satisfied~\eqref{eq:del}--\eqref{eq:flat}. A second test, \texttt{modeltest8.py}, selected a maximum matching by the switches of Lemma~\ref{lem:unmatched}. It checked the restriction on $x=0$, the lower bound of $2A$ on the number of positive-degree vertices, the completion bounds, and the exchange, extension and packing estimates. Restricted ranges through order 10 also tested completions with $h>u$. The counting arguments above justify the constraints for arbitrary orders.

\section{Formal verification}\label{sec:lean}
Parts of the argument were formalised in Lean~4 (v4.38.0-rc2) with Mathlib at commit \texttt{d39fa88}. All twelve modules compiled without \texttt{sorry}. A separate build reproduced the axiom report for the 23 declarations queried by \texttt{AllChecks.lean}. Across all 51 named lemmas and theorems, \texttt{Audit.lean} found no axioms beyond \texttt{propext}, \texttt{Classical.choice} and \texttt{Quot.sound}.
\begin{enumerate}[label=\textup{(\alph*)}]
\item For finite simple graphs, the files prove the deletion count of Section~3 in its undivided form, monotonicity $\operatorname{Crit}(S\cup\{v\})\subseteq\operatorname{Crit}(S)$ for dominating $S$, and the inequality obtained from~\eqref{eq:exact} by dropping the $2P$ terms on the left.
\item Given a proper two-colouring, they prove $X(S)\le 2\Gamma-|S|$ by constructing a minimal dominating set of size at least $(|S|+X(S))/2$. They also prove that a maximal independent set is a minimal dominating set.
\item The arithmetic includes~\eqref{eq:fact1} and~\eqref{eq:fact2}, the integer deductions in Corollary~\ref{cor:bound} from their stated hypotheses, the bounded searches for $(r,t)$ at gaps four and six in Section~\ref{sec:small}, and selected numerical inequalities used in Section~5.1.
\end{enumerate}
The formalisation does not cover the forest and matching arguments, the extension estimates, the exact pair identity and averaging, the weighted incidence argument, or the combinatorial arguments and computations of Sections~6--7. The integer certificates are checked separately. Neither theorem is formalised in full.

\section{The first failure of log-concavity}\label{sec:example}
Beaton and Schoonhoven~\cite[Proposition~1]{BS} exhibit a family of trees failing log-concavity. Du, Heilman and Panova~\cite[Figure~8]{DHP} give a 32-vertex example. Theorem~\ref{thm:finite} locates the minimum order at 27 and proves uniqueness at that order.

The tree below modifies the three branches in~\cite[Figure~2.1]{BS}. The centre $o$ has four neighbours $a,b,c,d$. Attach two pendant paths of length three to each of $a$ and $b$, three to $c$, and one leaf to $d$. Each length-three path contributes three new vertices.
\begin{center}
\setlength{\unitlength}{1pt}
\begin{picture}(416,154)
\color{linkink}\linethickness{0.7pt}
\put(207,134){\line(-5,-1){150}}
\put(207,134){\line(-1,-1){30}}
\put(207,134){\line(3,-1){90}}
\put(207,134){\line(6,-1){180}}
\put(207,134){\circle*{6}}
\put(207,146){\makebox(0,0){$o$}}
\multiput(57,104)(120,0){3}{\circle*{6}}
\multiput(57,104)(120,0){3}{\line(-1,-1){30}}
\multiput(57,104)(120,0){3}{\line(1,-1){30}}
\put(297,104){\line(0,-1){30}}
\put(387,104){\circle*{6}}
\put(387,104){\line(0,-1){30}}
\put(387,74){\circle*{5}}
\put(46,106){\makebox(0,0){$a$}}
\put(166,106){\makebox(0,0){$b$}}
\put(307,105){\makebox(0,0){$c$}}
\put(397,104){\makebox(0,0){$d$}}
\multiput(27,74)(60,0){6}{\line(0,-1){60}}
\multiput(27,74)(60,0){6}{\circle*{5}}
\multiput(27,44)(60,0){6}{\circle*{5}}
\multiput(27,14)(60,0){6}{\circle*{5}}
\put(297,74){\line(0,-1){60}}
\multiput(297,74)(0,-30){3}{\circle*{5}}
\end{picture}
\end{center}
The polynomial below gives $\gamma=9$. For $\Gamma=\alpha=16$, select $o$, the leaf at $d$, and the first and last vertices of each of the seven paths. This is an independent set of size 16. A matching of size 11 consists of the edge from $d$ to its leaf, one initial path edge at each of $a,b,c$, and all seven final path edges. This gives $\alpha\le27-11=16$. The gap is seven. Its first three nonzero coefficients are $d_9=2$, $d_{10}=75$ and $d_{11}=2{,}837$. The log-concavity inequality fails at index 10 since
\[
             75^2=5{,}625 < 5{,}674=2\cdot 2{,}837 .
\]
The coefficients still increase to a unique maximum $d_{17}=1{,}454{,}340$ and then decrease.

\paragraph{A direct polynomial check.} We specialise the path and branch computations of~\cite[Lemmas~4.2 and~4.3]{DHP}.
For a path on three vertices rooted at an endpoint, the polynomials $A+B$, $B$ and $C$ of Section~\ref{sec:comp} are $F=z+3z^2+z^3$, $G=z+z^2$ and $z$. At a vertex with $k$ such branches, set
\[
 A_k=z(F+z)^k,\qquad B_k=F^k-G^k,\qquad P_k=A_k+B_k,\qquad Q_k=A_k+F^k .
\]
Here $P_k$ counts dominating sets within the branch and $Q_k$ allows an undominated root. For $d$ and its leaf, the corresponding polynomials are $P=Q=2z+z^2$ and $B=z$. Separating the cases in which $o$ is selected or omitted, and excluding the case in which $o$ is undominated, gives
\[
        D(T,z)=(2z+z^2)\big(zQ_2^2Q_3+P_2^2P_3\big)-zB_2^2B_3.
\]
Direct enumeration of all $2^{27}$ subsets gives the same coefficients. The ancillary files include the tree encodings and both checks.

\section{Concluding remarks}
Combining the two theorems, a non-unimodal tree must have gap at least nine and order at least 29. At gap nine the order bound gives $29\le n\le77$. The present results do not settle gap nine. The tree in Section~\ref{sec:example} shows that log-concavity cannot replace unimodality in Theorem~\ref{thm:main}(ii).

\paragraph{Limits of the method.}
The structural rows~\eqref{eq:del}--\eqref{eq:flat} are homogeneous and linear in the counts for fixed $(g,n,a,j)$. To see a limitation, start with a path on 65 vertices. Attach two leaves to each vertex for one tree. For a second tree attach one leaf to each of the first 64 vertices and 66 leaves to the last. Each original vertex must be selected or have all its leaves selected. For minimality one takes either the original vertex alone or all its leaves at each position. Thus $n=195$, $\gamma=65$, $\Gamma=130$ and the two domination polynomials are
\[
 A=(z+3z^2+z^3)^{65},\qquad B=(2z+z^2)^{64}\big(z(1+z)^{66}+z^{66}\big).
\]
Exact expansion (\texttt{limits.py}) gives unique modes at 130 and 119, respectively, with both sequences unimodal. Yet $C=78{,}500A+B$ satisfies $C_{123}>C_{124}<C_{125}$, where $C_i=[z^i]C$. With $j=125$ we get $(c,t,r)=(54,71,49)$, satisfying~\eqref{eq:screen}. The same linear combination of the two count arrays satisfies all structural rows and the rise~\eqref{eq:rise}, but has $f=72(C_{124}-C_{123})<0$. Thus no certificate of form~\eqref{eq:cert} exists for this triple at any depth. This is a limitation of these constraints alone. The sum $C$ has leading coefficient $78{,}501$ and cannot be the domination polynomial of a single tree.

\paragraph{Where the tree hypothesis enters.}
Suppose a bipartite graph without isolated vertices has a non-unimodal domination polynomial and satisfies $X(S)\ge2\gamma-|S|$ for every dominating $S$. The counting argument of Section~3, apart from the matching estimate in~\eqref{eq:range}, still applies. The shift at the start of Section~5 uses only $Y\ge-r$, $Y\le b$ and $P\ge0$ in addition to~\eqref{eq:neg}. It gives $2t<rb$. Put $u=r-g$ and $p=rb-2t\ge1$. By~\eqref{eq:range2},
\[
 2n\le6t+2r-2g-4=3g^2-4-3p-u(3u-2)\le3g^2-7,
\]
since $u(3u-2)\ge0$ for integral $u$.

If such a graph has $\gamma$ pairwise disjoint closed neighbourhoods, the proof of Lemma~\ref{lem:forest} gives both the lower critical-count bound and the matching estimate. Proposition~\ref{prop:uniform} uses the matching but does not require acyclicity, so the order bounds of part (i) apply to these bipartite graphs as well. The small-gap arguments and tree enumeration require additional structure.

\clearpage
\section*{Data and code}
The ancillary files contain the four lists of integer certificates, their verifiers, the enumeration programs, results by order and the partial Lean project. The file \texttt{README.md} gives the correspondence between equations and programs. The two primary certificate checks require only Python~3.10 or later and its standard library.

\section*{Acknowledgments}
The author selected the problem, directed the research, and checked all arguments and computations. OpenAI's ChatGPT and Anthropic's Claude assisted with developing mathematical arguments, writing and checking code, partial formalisation, and drafting the manuscript. The author takes full responsibility for all content.

\end{document}